\documentclass[11pt]{amsart}
\usepackage{amssymb}
\usepackage[margin=1.1in]{geometry}
\usepackage{xcolor}
\usepackage[colorlinks=true,linkcolor=blue!55!black,citecolor=blue!55!black,urlcolor=blue!55!black]{hyperref}

\newtheorem{theorem}{Theorem}
\newtheorem{proposition}[theorem]{Proposition}
\newtheorem{lemma}[theorem]{Lemma}
\newtheorem{corollary}[theorem]{Corollary}

\newcommand{\F}{\mathbb{F}}
\newcommand{\Z}{\mathbb{Z}}
\newcommand{\Om}{\Omega}

\begin{document}

\title{The $a$-number of the maximal curves $y^q+y=x^{(q+1)/t}$}

\author{Mahyar Shafighi}
\address{Department of Mathematics, University of Missouri, Columbia, MO 65211, USA}
\email{mshafighi@missouri.edu}


\begin{abstract}
Let $q=p^e$ be a prime power and let $t\ge2$ be a divisor of $q+1$ with
$(q+1)/t\ge2$. We determine the $a$-number of the smooth projective curve
$\mathcal A_t$ over $\overline{\mathbb F}_p$ with affine model $y^q+y=x^{(q+1)/t}$,
which is $\mathbb F_{q^2}$-maximal. With $P=p^{e-1}$ and $s(p,t)$ the Dedekind sum, it is
\[
a(\mathcal A_t)=\frac{(p-1)(P+1)(q-t+1)}{4t}+\frac{(P-p)(t-1)(t-2)}{12t}-(q-1)\,s(p,t).
\]
This gives a closed answer to a question of Nourozi on the $a$-number of $\mathcal A_t$.
The cyclic group $\mu_L$, $L=(q^2-1)/t$, acts on $\mathcal A_t$ and
makes the Dieudonn\'e module of the Jacobian multiplicity free, so that Frobenius and
Verschiebung are monomial. This reduces the $a$-number to counting residues modulo $L$
with an order condition, which becomes a count of base-$p$ digit strings with a
congruence condition modulo $t$. The count is evaluated by a Fourier transform over the
$t$-th roots of unity.
\end{abstract}

\maketitle

\section{Introduction}
\label{sec:intro}

Let $k=\overline{\mathbb F}_p$ and let $X$ be a smooth projective curve over $k$
with Jacobian $J$. The \emph{$a$-number} of $X$ is
$a(X)=\dim_k\operatorname{Hom}(\alpha_p,J[p])$. Equivalently, $a(X)$ is the
dimension of the kernel of the Cartier operator on $H^0(X,\Om^1)$, that is, the
dimension of the space of exact holomorphic differentials \cite[Section~2]{MS}. The
dimension of $\operatorname{Hom}(\alpha_p,G)$ is defined in the same way for any commutative
group scheme $G$ over $k$ \cite[Section~1.5]{LiOort}, so $a(X)$ depends only on the
isomorphism class of the group scheme $J[p]$.

Let $q=p^e$ be a prime power and let $t\ge2$ be a divisor of $q+1$ such that
$m=(q+1)/t\ge2$. We study the curve
\begin{equation}\label{eq:curve}
\mathcal A_t:\qquad y^q+y=x^{m},\qquad m=\frac{q+1}{t}.
\end{equation}
The curve $\mathcal A_t$ is a quotient of the Hermitian curve $y^q+y=x^{q+1}$ (substitute
$u=x^t$), it has
genus $g=(q-1)(m-1)/2$ (proved below), and it is maximal over $\F_{q^2}$
(see \cite[Section~1]{Nourozi}). Nourozi
\cite[Theorem~3.2]{Nourozi} computed $a(\mathcal A_2)$ and posed the problem of determining the
$a$-number of $\mathcal A_t$ for general $t$ \cite[Problem~3.3]{Nourozi}. Theorem~\ref{thm:main}
below answers this question in closed form.

For coprime integers $h$ and $t\ge1$ let $s(h,t)$ be the Dedekind sum
\[
s(h,t)=\sum_{i=1}^{t-1}\Bigl(\Bigl(\frac it\Bigr)\Bigr)\Bigl(\Bigl(\frac{hi}t\Bigr)\Bigr),
\qquad ((x))=\begin{cases}x-\lfloor x\rfloor-\tfrac12,&x\notin\Z,\\ 0,&x\in\Z.\end{cases}
\]
It depends only on $h$ modulo $t$, and $s(1,t)=(t-1)(t-2)/(12t)$ \cite{RG}.

\begin{theorem}\label{thm:count}
Let $q=p^e$, $P=p^{e-1}$, and let $t\ge2$ divide $q+1$ with $(q+1)/t\ge2$. Then
\[
a(\mathcal A_t)=\sum_{c=1}^{p-1}\ \sum_{\substack{0\le d\le P-1\\ c+pd\equiv0\ (\mathrm{mod}\ t)}}(p-c)(P-d).
\]
\end{theorem}

\begin{theorem}\label{thm:main}
In the situation of Theorem~\ref{thm:count},
\[
a(\mathcal A_t)=\frac{(p-1)(P+1)(q-t+1)}{4t}+\frac{(P-p)(t-1)(t-2)}{12t}-(q-1)\,s(p,t).
\]
\end{theorem}

For $t=2$ we have $s(p,2)=0$, the second term vanishes, and the formula becomes
\[
a(\mathcal A_2)=\frac{(p-1)(p^{e-1}+1)(q-1)}{8},
\]
which is the result of Nourozi \cite[Theorem~3.2]{Nourozi} for this curve.

The curve $\mathcal A_t$ is also a curve of Fermat type: if $\theta\in\F_{q^2}$ satisfies
$\theta+\theta^q\ne0$ and $c^m=\theta+\theta^q$, then the functions
$z=(y-\theta)/(y+\theta^q)$ and $w=cx/(y+\theta^q)^t$ generate the function field of
$\mathcal A_t$ and satisfy $z^{q+1}+w^m=1$. For curves of Fermat type, Frank vom Braucke
\cite{vB} recently determined the action of the Cartier operator on holomorphic
differentials and expressed its rank as the number of lattice points satisfying a system of
congruences \cite[Corollary~3.5 and Proposition~4.1]{vB}, and showed that $a=g/2$ in the
maximal case with $q=p^2$ \cite[Corollary~4.16]{vB}. Theorem~\ref{thm:main} gives
$a(\mathcal A_t)$ in closed form for every $q=p^e$, by a different method. For $e=2$ we have
$p^2\equiv-1\pmod t$, hence $s(p,t)=0$, and Theorem~\ref{thm:main} gives
$a(\mathcal A_t)=g/2$, in agreement with \cite[Corollary~4.16]{vB}.

\subsection*{Outline of the proof}

The proof has four steps. Steps (1) and (2) are carried out in Section~\ref{sec:coh},
step (3) in Section~\ref{sec:digits}, and step (4) in Section~\ref{sec:dedekind}.

\begin{enumerate}
\item The curve has a cyclic group of symmetries. Under it, the $2g$-dimensional space
$M=H^1_{\mathrm{dR}}(\mathcal A_t)$ splits into $2g$ lines, each carrying a different
character; we label each line by an integer $U$. The lines spanned by holomorphic
differentials have labels in a set $A$ of size $g$, and $A$ has a simple description: if
we pair each label with a ``partner'' $\tau(U)$, then $A$ consists of the smaller label in
each pair.
\item Frobenius $F$ and Verschiebung $V$ commute with the symmetries, so they send a line
to a line, multiplying the label by $p$ (for $F$) or dividing it by $p$ (for $V$) modulo
$L$. This gives $a=\#\{U\in A:\ U/p\notin A\}$, where $U/p$ means $p^{-1}U$ modulo $L$.
\item Because $q^2-1=tL$, multiplication by $p$ acts as a cyclic shift on the base-$p$
digit strings of length $2e$ of the numbers $tU$, and passing to the partner swaps the two
halves of the string. Both conditions ``$U\in A$'' and ``$U/p\notin A$'' then become
comparisons of strings, and the condition that $tU$ be divisible by $t$ becomes a
congruence modulo $t$. This proves Theorem~\ref{thm:count}.
\item The resulting sum is evaluated with a Fourier transform over the $t$-th roots of
unity, which produces the Dedekind sum. This proves Theorem~\ref{thm:main}.
\end{enumerate}

\section{The de Rham cohomology of the curve}
\label{sec:coh}

\subsection{The curve and its symmetries}

Throughout, $q=p^e$, $t\ge2$ divides $q+1$, $m=(q+1)/t\ge2$, and
\[
L=m(q-1)=\frac{q^2-1}{t},\qquad\text{so that}\qquad q^2=tL+1,\quad \gcd(q,L)=\gcd(p,L)=1 .
\]
Note that $\gcd(m,q)=1$, and $\gcd(p,t)=1$ because $t\mid q+1$. The curve
\eqref{eq:curve} has a unique point $P_\infty$ at infinity, where $v_\infty(x)=-q$ and
$v_\infty(y)=-m$. Write $g$ for its genus. Since the partial derivative of $y^q+y-x^m$
with respect to $y$ is $1$, the affine curve is smooth, and the function $x$ is a local
parameter at every point of it, so $dx$ has neither zeros nor poles there. As a canonical
divisor has degree $2g-2$, the divisor of $dx$ is $(2g-2)P_\infty$.

For a divisor $D$ let $\mathcal L(D)=\{f\in k(\mathcal A_t)^\times:\ \operatorname{div}(f)+D\ge0\}\cup\{0\}$
be the Riemann--Roch space of $D$. The coordinate ring $k[x,y]$ of the affine curve is free
over $k[x]$ with basis $1,y,\dots,y^{q-1}$, and the monomial $x^iy^j$ has a pole of order
$qi+mj$ at $P_\infty$; because $\gcd(q,m)=1$ these orders are pairwise distinct for
$0\le j\le q-1$. Hence $\mathcal L(nP_\infty)$ has a basis consisting of the monomials
$x^iy^j$ with $i\ge0$, $0\le j\le q-1$ and $qi+mj\le n$.

Since $\gcd(q,m)=1$, every element of the semigroup $S=\langle q,m\rangle$ has exactly one
expression $qi+mj$ with $i\ge0$ and $0\le j\le q-1$. So $\dim\mathcal L(nP_\infty)$ is the
number of elements of $S$ that are at most $n$, which is $n+1$ minus the number of gaps of
$S$ once $n$ is large. By Riemann--Roch, $\dim\mathcal L(nP_\infty)=n+1-g$ for $n\ge2g-1$.
Therefore $g$ equals the number of gaps of $S$, and the number of gaps of the semigroup
generated by two coprime integers $q$ and $m$ is $(q-1)(m-1)/2$ (Sylvester). Thus
\begin{equation}\label{eq:2g2}
g=\frac{(q-1)(m-1)}2,\qquad 2g-2=(q-1)(m-1)-2=L-q-1 .
\end{equation}

A differential $f\,dx$ is holomorphic if and only if
$\operatorname{div}(f)+\operatorname{div}(dx)\ge0$, that is, $f\in\mathcal L\bigl((2g-2)P_\infty\bigr)$.
It follows that $H^0(\mathcal A_t,\Om^1)=\mathcal L\bigl((2g-2)P_\infty\bigr)\,dx$, and a basis of the
space of holomorphic differentials is given by the forms
\[
x^iy^j\,dx,\qquad i\ge0,\quad 0\le j\le q-1,\quad qi+mj\le 2g-2 .
\]

For every $\lambda\in k$ with $\lambda^L=1$ the map
$[\lambda]\colon(x,y)\mapsto(\lambda x,\lambda^my)$ is an automorphism of
\eqref{eq:curve}, because $\lambda^{mq}=\lambda^m$. Thus the group $\mu_L$ of $L$-th
roots of unity acts on the curve. We say that a vector $v$ in a $k$-vector space
with $\mu_L$-action has \emph{weight} $U\in\Z/L\Z$ if $[\lambda]^*v=\lambda^Uv$ for all
$\lambda\in\mu_L$. The differential $x^iy^j\,dx$ has weight
\[
U=i+1+mj ,
\]
because $x^i$, $y^j$ and $dx$ have weights $i$, $mj$ and $1$.

\subsection{The weights of \texorpdfstring{$H^1_{\mathrm{dR}}$}{H1dR}}

Let
\[
\mathcal W=\{U\in\Z:\ 1\le U\le L-1,\ m\nmid U\}.
\]
Among $1,\dots,L-1$ exactly $q-2$ numbers are multiples of $m$, so
$|\mathcal W|=L-q+1=(m-1)(q-1)=2g$. For $U\in\mathcal W$ define
\[
\tau(U)=qU \bmod L,\qquad \iota(U)=L-U,\qquad
\sigma(U)=pU\bmod L .
\]
We call $\tau(U)$ the \emph{partner} of $U$.

\begin{lemma}\label{lem:tau}
The maps $\tau$, $\iota$, $\sigma$ send $\mathcal W$ to itself and commute with each other.
Moreover $\tau$ and $\iota$ are involutions, $\sigma$ is a bijection, and $\tau$ has no
fixed point.
\end{lemma}
\begin{proof}
Since $q$ and $p$ are prime to $L$ and $m\mid L$, multiplication by $q$ or $p$ modulo
$L$ is a bijection that preserves divisibility by $m$; the same holds for
$U\mapsto -U$. All three maps are multiplications by units of $\Z/L\Z$, so they commute. From $q^2=tL+1\equiv1\pmod L$ we get
$\tau^2=\mathrm{id}$. If $\tau(U)=U$, then $(q-1)U\equiv0\pmod{m(q-1)}$, so $m\mid U$,
which is excluded.
\end{proof}

Because $\tau$ is a fixed-point-free involution on the $2g$ elements of $\mathcal W$, it
splits $\mathcal W$ into $g$ pairs $\{U,\tau(U)\}$. Let
\[
A=\{U\in\mathcal W:\ \tau(U)>U\}
\]
be the set of smaller elements of the pairs; $|A|=g$. If $U\in A$ then
$\tau(\iota U)=\iota(\tau U)=L-\tau(U)<L-U=\iota U$, so $\iota U\notin A$. Hence
\begin{equation}\label{eq:Wsplit}
\mathcal W=A\sqcup\iota(A).
\end{equation}

\begin{lemma}\label{lem:hol}
The weights of the basis forms $x^iy^j\,dx$ of $H^0(\mathcal A_t,\Om^1)$ are pairwise
distinct and are exactly the elements of $A$.
\end{lemma}
\begin{proof}
Take a basis form and put $U=i+1+mj$. Since $qmj=mj+Lj$, we have
\[
qU\equiv q(i+1)+mj\pmod L .
\]
By \eqref{eq:2g2}, the condition $qi+mj\le 2g-2$ is the same as
$q(i+1)+mj\le L-1$. So $q(i+1)+mj$ is already a number in $[1,L-1]$, which gives
$\tau(U)=q(i+1)+mj>i+1+mj=U$. The same inequality gives $q(i+1)<L<mq$, hence
$1\le i+1<m$. Therefore $U\in\mathcal W$ (in particular $m\nmid U$) and $(i,j)$ can be read
off from $U=(i+1)+mj$. So the $g$ basis forms have $g$ distinct weights lying in $A$,
and since $|A|=g$ they fill $A$.
\end{proof}

Now let $M=H^1_{\mathrm{dR}}(\mathcal A_t/k)$, a space of dimension $2g$, and let
$\omega=H^0(\Om^1)\subset M$. Since $L$ is prime to $p$, the group $\mu_L$ acts
semisimply on $M$, so $M$ is the direct sum of its weight spaces. By Oda \cite[Corollary~5.2 and p.~121]{Oda} there is an exact sequence
$0\to\omega\to M\to H^1(\mathcal O)\to0$, which is compatible with automorphisms, and
Serre duality gives $H^1(\mathcal O)\cong\omega^\vee$ compatibly with automorphisms. A line of
weight $U$ in $\omega$ therefore gives a line of weight $-U\equiv\iota(U)$ in $M/\omega$. Combining this with
Lemma~\ref{lem:hol} and \eqref{eq:Wsplit}, we obtain the following.

\begin{corollary}\label{cor:mult}
$M=\bigoplus_{U\in\mathcal W}M_U$, where each weight space $M_U$ is a line, and
$\omega=\bigoplus_{U\in A}M_U$.
\end{corollary}

\subsection{Frobenius, Verschiebung and the \texorpdfstring{$a$}{a}-number}

Let $F\colon M^{(p)}\to M$ and $V\colon M\to M^{(p)}$ be the linear maps induced by the
relative Frobenius and the Verschiebung. Oda \cite{Oda} defines on $M$ the maps $F$ (Definition~5.3) and $V$ (Definition~5.6, through the
Cartier operator), makes $M$ a module over the Dieudonn\'e ring generated by $F$ and $V$
(Definition~5.8, using Corollary~5.2), and shows that for a smooth proper curve with a rational
point this module is the Dieudonn\'e module of the $p$-torsion group scheme $J[p]$ of the
Jacobian (Corollary~5.12; for a curve the condition on the image in that corollary is empty,
because $\Om^2=0$). The facts below are in Oda. The description of the $a$-number as the
dimension of the kernel of the Cartier operator on $H^0(\Om^1)$ is in
Montanucci--Speziali \cite[Section~2]{MS}.
\begin{enumerate}
\item[(i)] $\ker F=\omega^{(p)}$ \cite[Proposition~5.4]{Oda}; the kernel there is the space of closed
holomorphic differentials, which is $\omega$ because $\Om^2=0$;
\item[(ii)] $VF=0=FV$, $\ker V=\operatorname{Im}F$ and $\ker F=\operatorname{Im}V$
\cite[Definition~5.8 and the sentence after it, p.~124]{Oda};
\item[(iii)] $V$ restricts to a linear map $V|_\omega\colon\omega\to\omega^{(p)}$ which is
the linearization of the Cartier operator \cite[Definition~5.6]{Oda}, so that
$a(X)=\dim_k\ker(V|_\omega)$.
\end{enumerate}

Next we see how $F$ and $V$ interact with the weights. The relative Frobenius
$\mathrm{Fr}\colon X\to X^{(p)}$ satisfies
$\mathrm{Fr}\circ[\lambda]=[\lambda]^{(p)}\circ\mathrm{Fr}$, where $[\lambda]^{(p)}$ is the
base change of $[\lambda]$. For $v\in M_U$ we have
$([\lambda]^{(p)})^*v^{(p)}=(\lambda^Uv)^{(p)}=\lambda^{pU}v^{(p)}$. If we define the weight
spaces $M^{(p)}_W$ of $M^{(p)}$ with respect to $([\lambda]^{(p)})^*$, this says
$M^{(p)}_W=(M_{\sigma^{-1}W})^{(p)}$. Since $F$ and $V$ commute with automorphisms in
the sense $[\lambda]^*F=F([\lambda]^{(p)})^*$ and $([\lambda]^{(p)})^*V=V[\lambda]^*$, we
get
\[
F\bigl(M^{(p)}_{W}\bigr)\subseteq M_{W},\qquad V(M_W)\subseteq M^{(p)}_W .
\]
In words: $F$ sends the line $(M_U)^{(p)}$ to the line $M_{pU}$, and $V$ sends the line
$M_W$ to the line $(M_{p^{-1}W})^{(p)}$ (labels taken modulo $L$).

\begin{proposition}\label{prop:count}
$a(\mathcal A_t)=\#\{U\in A:\ \sigma^{-1}(U)\notin A\}$.
\end{proposition}
\begin{proof}
For a label $U\in\mathcal W$ the line $(M_U)^{(p)}$ lies in $\ker F=\omega^{(p)}$ exactly
when $U\in A$ (Corollary~\ref{cor:mult}). If $U\notin A$, then $F$ is injective on
this line and maps it onto the line $M_{\sigma U}$. Since $M^{(p)}$ is the sum of these
lines, the image of $F$ is the sum of the lines $M_{\sigma U}$ with $U\notin A$, and
\[
\ker V=\operatorname{Im}F=\bigoplus_{U\in\mathcal W\setminus A}M_{\sigma U}.
\]
Now $\omega=\bigoplus_{W\in A}M_W$, so $\ker(V|_\omega)$ is the sum of those lines
$M_W$ with $W\in A$ and $W=\sigma U$ for some $U\notin A$; that is, $W\in A$ and
$\sigma^{-1}W\notin A$. Apply (iii).
\end{proof}

It is convenient to rewrite this count in terms of $Z=\sigma^{-1}(U)$. Since
$Z\in\mathcal W$ and ``$Z\notin A$'' means ``$\tau(Z)<Z$'', Proposition~\ref{prop:count}
says
\begin{equation}\label{eq:aZ}
a=\#\{Z\in\mathcal W:\ \tau(Z)<Z\ \text{ and }\ \tau(\sigma Z)>\sigma Z\}.
\end{equation}

\section{Proof of Theorem~\ref{thm:count}}
\label{sec:digits}

Put $N=q^2-1=tL$ and $P=p^{e-1}$, so that $q=pP$. To each $Z\in\mathcal W$ associate the
integer $Y=tZ$, which is divisible by $t$ and lies in $[t,N-t]$, and write it in base $p$
with $2e$ digits:
\[
Y=\sum_{i=0}^{2e-1}y_ip^i,\qquad 0\le y_i\le p-1,
\]
where not all $y_i$ equal $p-1$ (as $Y<N=p^{2e}-1$). Split the digit string into two
halves,
\[
Y=h\,q+l,\qquad h=(y_{2e-1}\cdots y_e)_p,\quad l=(y_{e-1}\cdots y_0)_p,\qquad 0\le h,l\le q-1 .
\]
We now express the arithmetic of $Z$ in terms of this digit string. Since
$p^{2e}\equiv1\pmod N$, the number $pY\bmod N$ has the same digits as $Y$ rotated
cyclically by one place, the top digit moving to the bottom; moreover
$t\sigma(Z)=pY\bmod N$, because $t(pZ-kL)=pY-kN$ for the integer $k$ with
$\sigma(Z)=pZ-kL$. In the same way $qY\bmod N$ is $Y$ rotated by $e$ places, that is
$l\,q+h$, and $t\tau(Z)=qY\bmod N$; so passing to the partner exchanges the two halves
of the string. Next, $m\mid Z$ if and only if $q+1\mid Y$, because $q+1=tm$ and $Y=tZ$.
Since $Y=hq+l\equiv l-h\pmod{q+1}$ with $|l-h|<q+1$, this happens if and only if $h=l$.
Finally, since $t\mid q+1$, we also have $Y=hq+l\equiv l-h\pmod t$, and
therefore
\begin{equation}\label{eq:divt}
t\mid Y\iff h\equiv l\pmod t .
\end{equation}

Integers in $[0,N)$ compare like their digit strings read from the top, so we can now
rewrite the two conditions in \eqref{eq:aZ}. By the above, $\tau(Z)<Z$ means
$lq+h<hq+l$, that is $(q-1)(h-l)>0$, that is $h>l$. For the second condition, let
$h_1,l_1$ be the two halves of $pY\bmod N$, which is the digit string of
$t\sigma(Z)$. Then $\tau(\sigma Z)>\sigma Z$ means $l_1>h_1$ by the same argument. To
compute $h_1,l_1$, write the leading digits as $a_0=y_{2e-1}$ and $b_0=y_{e-1}$, so that
\[
h=a_0P+H,\qquad l=b_0P+L',\qquad 0\le H,L'<P.
\]
Rotating the string by one place gives
\[
h_1=Hp+b_0,\qquad l_1=L'p+a_0 .
\]
For $e=1$ the numbers $H,L'$ are $0$.

The first condition now says that $a_0>b_0$, or $a_0=b_0$ and $H>L'$. The second says
that $H<L'$, or $H=L'$ and $b_0<a_0$. We check the three cases for $a_0$ and $b_0$.
\begin{itemize}
\item If $a_0<b_0$, the first condition fails.
\item If $a_0=b_0$, the first condition needs $H>L'$ and the second needs $H<L'$; they
are incompatible.
\item If $a_0>b_0$, the first condition holds and the second reduces to $H\le L'$.
\end{itemize}
Finally, the digits $(a_0,b_0,H,L')$ determine $Y$. If $a_0>b_0$, then $h>l$, and since
$b_0\le p-2$ not all digits of $Y$ equal $p-1$, so $0<Y<N$. If moreover $t\mid Y$, then,
because $t\mid N$, we have $t\le Y\le N-t$, so $Z=Y/t$ lies in $[1,L-1]$, and
$Z\in\mathcal W$ because $h\ne l$. By \eqref{eq:divt} the divisibility $t\mid Y$ is the
condition $h\equiv l\pmod t$, which reads
\[
(a_0-b_0)P-(L'-H)\equiv0\pmod t .
\]
Since $pP=q\equiv-1\pmod t$, multiplication by the unit $p$ turns this into
\begin{equation}\label{eq:cong}
(a_0-b_0)+p\,(L'-H)\equiv0\pmod t .
\end{equation}
Therefore
\begin{equation}\label{eq:tuples}
a=\#\bigl\{(a_0,b_0,H,L'):\ 0\le b_0<a_0\le p-1,\ \ 0\le H\le L'<P,\ \
\text{\eqref{eq:cong} holds}\bigr\}.
\end{equation}

Put $c=a_0-b_0$ and $d=L'-H$. For given $c\in[1,p-1]$ there are $p-c$ pairs
$(a_0,b_0)$ with $0\le b_0<a_0\le p-1$ and $a_0-b_0=c$, and for given $d\in[0,P-1]$ there
are $P-d$ pairs $(H,L')$ with $0\le H\le L'<P$ and $L'-H=d$. Condition \eqref{eq:cong}
involves only $c$ and $d$. So \eqref{eq:tuples} gives
\[
a=\sum_{c=1}^{p-1}\ \sum_{\substack{0\le d\le P-1\\ c+pd\equiv0\ (\mathrm{mod}\ t)}}(p-c)(P-d).
\]
This proves Theorem~\ref{thm:count}.\qed

\section{Proof of Theorem~\ref{thm:main}}
\label{sec:dedekind}

Let $\zeta=e^{2\pi i/t}$. We need two sums over the nontrivial $t$-th roots of unity.

\begin{lemma}\label{lem:cot}
Let $h$ be an integer prime to $t$. Then
\[
\sum_{k=1}^{t-1}\frac1{1-\zeta^k}=\frac{t-1}2,\qquad
\sum_{k=1}^{t-1}\frac1{(1-\zeta^k)(1-\zeta^{hk})}=\frac{t-1}4-t\,s(h,t).
\]
In particular $\sum_{k=1}^{t-1}(1-\zeta^k)^{-2}=\frac{t-1}{4}-t\,s(1,t)=-\frac{(t-1)(t-5)}{12}$.
\end{lemma}
\begin{proof}
For $|z|=1$, $z\ne1$, we have $\frac1{1-z}+\frac1{1-\bar z}=\frac{1}{1-z}-\frac{z}{1-z}=1$.
Pairing $k$ with $t-k$ gives the first sum. For the second, write
$z=e^{i\theta}$; then $\frac1{1-z}=\frac12+\frac i2\cot\frac\theta2$, so
\[
\frac1{(1-\zeta^k)(1-\zeta^{hk})}=\frac14-\frac14\cot\frac{\pi k}t\cot\frac{\pi hk}t
+\frac i4\Bigl(\cot\frac{\pi k}t+\cot\frac{\pi hk}t\Bigr).
\]
The sums over $k$ of the cotangents vanish, since $k\mapsto t-k$ changes their sign, and
\[
\sum_{k=1}^{t-1}\cot\frac{\pi k}t\cot\frac{\pi hk}t=4t\,s(h,t)
\]
by \cite{RG}. This proves
the second formula, and the third follows by taking $h=1$ and $s(1,t)=\frac{(t-1)(t-2)}{12t}$.
\end{proof}

By Theorem~\ref{thm:count} and the orthogonality relation
$\frac1t\sum_{k=0}^{t-1}\zeta^{kn}=1$ if $t\mid n$ and $0$ otherwise,
\[
a=\frac1t\sum_{k=0}^{t-1}G(\zeta^k)\,D(\zeta^{pk}),\qquad
G(x)=\sum_{c=1}^{p-1}(p-c)x^c,\quad D(y)=\sum_{d=0}^{P-1}(P-d)y^d .
\]
The term $k=0$ is $G(1)D(1)=\frac{p(p-1)}2\cdot\frac{P(P+1)}2$. Fix $k\ne0$ and put
$x=\zeta^k$ and $y=x^p=\zeta^{pk}$; both differ from $1$, because $\gcd(p,t)=1$. Put
$u=1-x$ and $v=1-y$. The standard formula
$\sum_{n=0}^{r-1}(r-n)z^n=\frac{r-(r+1)z+z^{r+1}}{(1-z)^2}$ for $z\ne1$ gives
\[
G(x)=\frac{p-(p+1)x+x^{p+1}}{u^2}-p=\frac{x\bigl[(p-1)+y-px\bigr]}{u^2},\qquad
D(y)=\frac{P-(P+1)y+y^{P+1}}{v^2}.
\]
Since $y^P=x^{pP}=x^q=x^{-1}$, we have $y^{P+1}=y/x$, so
\[
D(y)=\frac{Px-(P+1)xy+y}{x\,v^2}.
\]
Substituting $x=1-u$ and $y=1-v$ we find $(p-1)+y-px=pu-v$ and
$Px-(P+1)xy+y=u+Pv-(P+1)uv$. Hence
\begin{align*}
G(x)D(y)&=\frac{(pu-v)\bigl(u+Pv-(P+1)uv\bigr)}{u^2v^2}\\
&=\frac{pu^2+(pP-1)uv-Pv^2-(P+1)uv(pu-v)}{u^2v^2}\\
&=\frac p{v^2}-\frac P{u^2}+\frac{q-1}{uv}+\frac{P+1}u-\frac{p(P+1)}v .
\end{align*}
We now sum over $k=1,\dots,t-1$. As $k\mapsto pk$ permutes the nonzero residues modulo $t$,
the sums of $1/u$ and of $1/v$ both equal $(t-1)/2$, and the sums of $1/u^2$ and of
$1/v^2$ both equal $-(t-1)(t-5)/12$, by Lemma~\ref{lem:cot}; the sum of $1/(uv)$ is
$(t-1)/4-t\,s(p,t)$. Therefore
\[
ta=\frac{p(p-1)P(P+1)}4+(P-p)\frac{(t-1)(t-5)}{12}+(q-1)\Bigl(\frac{t-1}4-t\,s(p,t)\Bigr)
-\frac{(p-1)(P+1)(t-1)}2 .
\]
Put $X=(p-1)(P+1)$ and $Y=P-p$; then $X+Y=pP-1=q-1$ and $p(p-1)P(P+1)=qX$. Replacing
$q-1$ by $X+Y$ in the term $(q-1)(t-1)/4$ gives
\[
ta=\frac{X(q-t+1)}4+\frac{Y(t-1)(t-2)}{12}-t(q-1)\,s(p,t),
\]
because $\frac q4-\frac{t-1}2+\frac{t-1}4=\frac{q-t+1}4$ and
$\frac{(t-1)(t-5)}{12}+\frac{t-1}4=\frac{(t-1)(t-2)}{12}$. Dividing by $t$ gives the
stated formula.\qed

\end{document}